\documentclass[11pt,reqno]{amsart}
\usepackage[T1]{fontenc}
\usepackage{lmodern}
\usepackage[a4paper,textwidth=15.3cm,textheight=23cm,centering]{geometry}
\usepackage{mathtools,amssymb,booktabs}
\usepackage[expansion=false]{microtype}
\usepackage[unicode,hidelinks]{hyperref}
\hypersetup{pdftitle={Bennett's problem on Nörlund matrices acting on ℓᵖ},
  pdfauthor={Georgios Stylogiannis},pdfsubject={Initial interval testing and boundedness on sequence spaces}}

\newtheorem{theorem}{Theorem}[section]
\newtheorem{proposition}[theorem]{Proposition}
\newtheorem{lemma}[theorem]{Lemma}
\newtheorem{corollary}[theorem]{Corollary}
\theoremstyle{definition}
\newtheorem{example}[theorem]{Example}
\numberwithin{equation}{section}
\newcommand{\Z}{\mathbb Z}
\newcommand{\N}{\mathbb N_0}
\newcommand{\ind}{\mathbf 1}
\newcommand{\norm}[1]{\lVert #1\rVert}
\newcommand{\D}{\mathcal D}
\newcommand{\M}{\mathcal M}
\newcommand{\F}{\mathcal F}
\newcommand{\R}{\mathcal R}
\newcommand{\doi}[1]{\href{https://doi.org/#1}{\textnormal{doi:#1}}}
\DeclareMathOperator{\rank}{rank}
\allowdisplaybreaks[1]
\title[Bennett's problem on N\"orlund matrices]{Bennett's problem on N\"orlund matrices acting on $\ell^p$}
\author{Georgios Stylogiannis}
\email{g.stylog@gmail.com}
\email{stylog@math.auth.gr}
\address{Department of Mathematics\\
Aristotle University of Thessaloniki\\
54124 Thessaloniki, Greece.}
\date{13-12-2026}

\begin{document}
\begin{abstract}
We answer a question of Grahame Bennett by characterizing the nonnegative
N\"orlund matrices that are bounded on $\ell^p$, $1<p<\infty$.
Testing on the sequences of $J$ ones followed by zeros determines
the norm up to a factor depending only on $p$. An equivalent criterion
uses relative increments of the partial sums on disjoint dyadic intervals.
Even for positive weights with doubling partial sums, boundedness can
hold precisely above a prescribed exponent. The proof uses a weighted
convolution inequality on the integers and a comparison between the
masses of nested intervals and counts in a generalized arithmetic
progression.
\end{abstract}
\maketitle

\section{Introduction}

How much can one learn about an infinite matrix by applying it to the
sequences
\[
 (1,0,0,\ldots),\qquad (1,1,0,\ldots),\qquad
 (1,1,1,0,\ldots),\quad\ldots\,?
\]
For a nonnegative N\"orlund matrix these sequences determine boundedness
on $\ell^p$ and even give the norm up to a factor depending only on $p$.
This answers the mapping problem singled out by Bennett
\cite[pp.~423, 425]{B87} and revisited in \cite[p.~396]{B98}.

Let $a_0>0$, $a_n\ge0$ for $n\ge1$, and write $A_n=\sum_{s=0}^n a_s$,
with $A_n=0$ for $n<0$. The associated N\"orlund matrix is
\[
 N_a=
 \begin{pmatrix}
  1&0&0&\cdots\\
  a_1/A_1&a_0/A_1&0&\cdots\\
  a_2/A_2&a_1/A_2&a_0/A_2&\cdots\\
  \vdots&\vdots&\vdots&\ddots
 \end{pmatrix},
 \qquad
 (N_ax)_n=\frac{1}{A_n}\sum_{k=0}^n a_{n-k}x_k .
\]
We index sequences by $\N=\{0,1,\ldots\}$. For $J\ge1$ let
$u_J=\ind_{[0,J)}$. Summing the last $J$ weights through $n$,
or all the weights when $n<J$, gives
\begin{equation}\label{window}
 (N_a u_J)_n=\frac{A_n-A_{n-J}}{A_n}.
\end{equation}
Since $\norm{u_J}_p^p=J$, testing gives a lower bound for the $p$th
power of the norm, namely
\begin{equation}\label{test}
 \tau_p(a)=\sup_{J\ge1}\frac{1}{J}\sum_{n\ge0}
                 \left(1-\frac{A_{n-J}}{A_n}\right)^p .
\end{equation}
\begin{theorem}\label{main}
Let $1<p<\infty$. The matrix $N_a$ is bounded on $\ell^p$ if and only
if $\tau_p(a)<\infty$. More precisely,
\begin{equation}\label{normbound}
 \tau_p(a)\ \le\ \norm{N_a}_{\ell^p\to\ell^p}^{\,p}
                    \ \le\ C_p\,\tau_p(a),
\end{equation}
where $C_p$ is independent of the weights.
\end{theorem}

Here and below $\norm{x}_p=(\sum_{n\ge0}|x_n|^p)^{1/p}$ and the
bounds allow infinite values. Each coordinate of $N_ax$ is a finite sum,
and $|N_ax|\le N_a|x|$ by positivity. For the arithmetic means $a_n=1$
one can see exactly what testing loses. Indeed,
\[
 \frac{\norm{N_a u_J}_p^p}{J}
  =1+J^{p-1}\sum_{m>J}m^{-p}
  \ \longrightarrow\ 1+\frac1{p-1}.
\]
Comparison with the integral from $J$ to infinity shows that every
term on the left is bounded by the limit. Hence $\tau_p(a)=p/(p-1)$,
whereas Hardy's inequality with its best constant
\cite[Theorem~326]{HLP} gives $\norm{N_a}_{\ell^p\to\ell^p}=p/(p-1)$.
In particular $C_p$ must be at least $(p/(p-1))^{p-1}$.

\subsection{The mapping problem}
N\"orlund means have their origin in the summation of
series, where the matrix is applied to the sequence of partial sums.
Hardy \cite[Chapter~IV, notes to \S4.1]{Hardy} traces the general
definition to Voronoi in 1902 and independently to N\"orlund
\cite{Norlund}. The classical question of regularity asks whether
$N_a$ preserves the limit of every convergent sequence. For nonnegative
weights this holds exactly when $a_n/A_n\to0$
\cite[\S4.2, Theorem~16]{Hardy}. In fact, testing the first coordinate
vector gives necessity. Conversely, for each fixed $k$,
$a_{n-k}/A_n\le a_{n-k}/A_{n-k}\to0$. Splitting a convergent sequence
into a finite initial segment and a tail close to its limit gives the
claim, since the rows sum to one.

Regularity alone gives little control over the size of the means in
$\ell^p$. Borwein and Cass \cite[Theorems~2 and~3]{BC} proved that
\begin{equation}\label{bc}
 \sup_{n\ge1}\frac{n a_n}{A_n}<\infty
\end{equation}
suffices for boundedness for every $1<p<\infty$. They also showed that
$a_n=\exp(n^\theta)$, $0<\theta<1$, gives an unbounded matrix for every
such $p$. These means are regular, since $a_{n-k}/a_n\to1$ for each
fixed $k$ and hence $A_n/a_n\to\infty$.

In 1987 Bennett \cite[\S8, p.~423]{B87} described N\"orlund means as
the last of the familiar summability methods still awaiting a solution
of the $\ell^p$ mapping problem. He observed that ``the problem is not
without its glamour.'' His formulation used strictly positive weights.
Theorem~\ref{main} allows zeros as well.

One can see the difficulty by comparing two matrices in Bennett's
discussion. Reversing
the first $n+1$ entries in row $n$ replaces $a_{n-k}/A_n$ by $a_k/A_n$.
For the latter matrix the weights of the individual coordinates retain
the same relative proportions as $n$ increases. For $N_a$ the weights
move with the row. Bennett's criteria for weighted means
\cite[Theorem~3]{B87} therefore leave a separate question for $N_a$.

In a note added in proof \cite[p.~425]{B87}, Bennett recorded the
advance of Cass and Kratz \cite[Theorem~1]{CK}. For positive weights
eventually given by a logarithmico-exponential function, they obtained
boundedness precisely when $\lim_{n\to\infty}na_n/A_n$ is finite.
Borwein
\cite[Theorem~1]{Bo93} proved that whenever this limit exists in
$[0,\infty]$, boundedness is equivalent to its finiteness. His example
of the indicator of the squares \cite[\S4]{Bo93} shows why a general
characterization must go beyond \eqref{bc}. At $n=m^2$ the ratio is
$m^2/(m+1)$, yet the matrix is bounded for every $1<p<\infty$.

For nonincreasing weights, Johnson, Mohapatra and Ross
\cite[Theorem~1 and its corollary]{JMR} proved the sharp universal
upper bound $p/(p-1)$, with equality when the weights have a positive
limit. Bennett returned to the general boundedness question in 1998
\cite[p.~396]{B98}. Further sufficient conditions came from estimates
for triangular matrices \cite[\S4]{Bo98} and their extensions to
generalized N\"orlund means \cite{ST}. Sinnamon \cite[\S2]{Sinn}
used the convolution form of the Borwein--Cass estimate in the study of
power series representations. Borwein and Kratz
\cite[pp.~175--176, Proposition~1]{BK} placed the same estimate in
the setting of weighted convolution operators on $\Z$, explaining
the role of the restriction to one-sided sequences. Cuny and Weber
\cite[p.~69]{CW} proved boundedness on $\ell^p$ for weights satisfying
a dominated weighted ergodic theorem in $L^p$.

The case $p=2$ of Theorem~\ref{main} follows from the Hilbert space
testing theorem in \cite[Theorem~2.1]{GS}. Indeed, identifying a sequence
with its Taylor series is an isometry from $\ell^2$ onto the Hardy
space $H^2$. The proof there uses Hankel operators. The same paper
\cite[Theorem~1.1]{GS} shows that the quadratic test characterizes
boundedness on all the Hardy spaces $H^r$, $1<r<\infty$. For sequence
spaces the exponent in \eqref{test} is essential. Example~\ref{critical}
exhibits this dependence even for strictly positive weights with
doubling partial sums. Decreasing sequences detect
boundedness by \eqref{cone} but can miss the norm
(Proposition~\ref{strict}). By Proposition~\ref{cesaro}, the best
constant in \eqref{normbound} tends to infinity with $p$.

\subsection{The idea of the proof}
At any one length the test controls a sum of $p$th powers of relative
increments of the partial sums (Section~\ref{blocks}). The difficulty is that a general
sequence involves many lengths at once. Summing a separate norm
estimate at each length would introduce a factor depending on the
size of the support.

We first cut the coefficients into blocks, starting a new block each
time $A_n$ reaches twice its value at the start of the current block.
This reduces the upper bound to a convolution inequality on $\Z$
(Section~\ref{convolution}). We then group nested dyadic intervals
of comparable mass. After this grouping the only possible loss comes
from points belonging to many intervals of successively smaller mass
(Section~\ref{reduction}).

The key observation is that if the convolution is large on those
points, two sums $s+t$ and $s+t'$ with a common summand $s$ can be
used to select one length for the entire argument. The smaller
intervals at which the other sums stop are disjoint. This permits an
estimate at the selected length even when those intervals vary in
size. The resulting collection of pairs has few distinct differences.
We explain the additive facts needed to exploit this in
Section~\ref{additive}, and carry out the selection and counting
argument in Sections~\ref{selection} and~\ref{finish}.

\section{Reading the test from the weights}\label{blocks}

In this section we derive consequences of Theorem~\ref{main}. The
comparison between the tests themselves is elementary and will help
explain the choice of convolution estimate below.

All intervals of indices consist of integers. A dyadic length is a
power of two, starting at $1$. Write $X\lesssim_p Y$ if $X\le C_pY$
for a positive constant depending only on $p$, and $X\asymp_p Y$ if
both inequalities hold. Omission of the subscript means the constants
are absolute. Constants may vary from line to line.

\subsection{Disjoint intervals}
Set $c_n=a_n/A_n$. For $J\ge1$ and $j\ge0$ write
\[
 I_{j,J}=[jJ,(j+1)J),\qquad
 \delta_{j,J}=1-\frac{A_{jJ-1}}{A_{(j+1)J-1}}.
\]
Thus $\delta_{j,J}$ is the mass of one block divided by the total mass
through the end of that block. In particular $\delta_{0,J}=1$.

\begin{corollary}\label{blocktest}
For $1<p<\infty$,
\begin{align}
 \norm{N_a}_{\ell^p\to\ell^p}^{\,p}
 &\asymp_p \sup_{J\ \mathrm{dyadic}}\sum_{j\ge0}\delta_{j,J}^p
 \label{blocka}\\
 &\asymp_p \sup_{J\ \mathrm{dyadic}}\sum_{j\ge0}
       \min\left\{1,\sum_{n\in I_{j,J}} c_n\right\}^{p}.
 \label{blockc}
\end{align}
\end{corollary}

\begin{proof}
Fix $J$ and put $t_j=(j+1)J-1$. For $t_j\le n<t_j+J$,
\[
 (N_a u_{2J})_n=1-\frac{A_{n-2J}}{A_n}
 \ \ge\ 1-\frac{A_{t_j-J}}{A_{t_j}}=\delta_{j,J}.
\]
The indicated intervals in $n$ are disjoint, so
$J\sum_j\delta_{j,J}^p\le\norm{N_a u_{2J}}_p^p\le2J\tau_p(a)$.

Conversely, for $n\in I_{j,J}$, the last $J$ weights through $n$
come from at most two blocks. The part from the preceding block,
divided by $A_n$, is at most $\delta_{j-1,J}$, interpreted as zero
for $j=0$. The part from the current block satisfies
\[
 \frac{A_n-A_{jJ-1}}{A_n}\le
 \frac{A_{(j+1)J-1}-A_{jJ-1}}{A_{(j+1)J-1}}=\delta_{j,J}.
\]
Hence $J^{-1}\norm{N_a u_J}_p^p\le 2^p\sum_j\delta_{j,J}^p$.
Given an arbitrary length $L$, choose a dyadic $J$ with
$L\le J<2L$ and use $N_a u_L\le N_a u_J$. This proves
\eqref{blocka} by Theorem~\ref{main}.

Finally, $1-c_n=A_{n-1}/A_n$, including $n=0$. If
$x=\sum_{n\in I_{j,J}}c_n$, then
\[
 (1-e^{-1})\min\{1,x\}
 \le 1-e^{-x}
 \le 1-\prod_{n\in I_{j,J}}(1-c_n)
 =\delta_{j,J}\le\min\{1,x\}.
\]
The first inequality follows by concavity on $[0,1]$ and monotonicity
beyond $1$. The last follows by induction on the number of factors.
This proves \eqref{blockc}.
\end{proof}

The last test uses only the Taylor coefficients of
$G_a(z)=\sum_{n\ge0}c_nz^n$. In the quadratic case a version of the
truncated block test appears in \cite[Theorem~5.1]{GS}, with the
blocks shifted by one index. To recover the Borwein--Cass criterion,
put $C=\sup_{n\ge1}nc_n$. If $C<\infty$, then for $j\ge1$,
\[
 \sum_{n\in I_{j,J}} c_n\le\sum_{n=jJ}^{(j+1)J-1}\frac{C}{n}
 \le\frac{C}{j}.
\]
Thus \eqref{blockc} is finite whenever $p>1$.

For Borwein's squares \cite[\S4]{Bo93}, counting squares amounts to counting integers in $[\sqrt{jJ},\sqrt{(j+1)J})$.
There are at most $\sqrt{(j+1)J}-\sqrt{jJ}+1$ such integers and
exactly $\lceil\sqrt{(j+1)J}\rceil$ squares below $(j+1)J$, including
zero. Thus the fraction contributed by the block is at most
\[
  \frac{\sqrt{(j+1)J}-\sqrt{jJ}+1}{\sqrt{(j+1)J}} .
\]
For $1\le j\le J$ this is at most $2/j$. For $j>J$, consecutive
squares would have distance greater than $J$, so a block of positive
mass contains just one square $m^2$, with $m\ge J$. Its fraction is
$1/(m+1)$. Thus the tail of the block sum is at most
$\sum_{m\ge J}(m+1)^{-p}$. The bound is uniform in $J$ for every $p>1$.

\subsection{Prescribing the range of exponents}
By \eqref{test}, boundedness for one $p$ implies boundedness for every
larger finite exponent. The test with $J=1$ gives the necessary
condition $c\in\ell^p$. The following example separates that condition
from boundedness while keeping all the weights strictly positive.

\begin{example}\label{critical}
For each $r>1$ there are strictly positive weights with
$\sup_{n\ge1}A_{2n}/A_n<\infty$ and $c\in\ell^p$ for every $p>1$ such
that the set of finite exponents $p>1$ for which $N_a$ is bounded is
$(r,\infty)$. One can also obtain $[r,\infty)$ or the empty set under
the same hypotheses.
\end{example}

\begin{proof}
Place a total mass $b_j$, where $0<b_j\le1/2$, uniformly on
\[
  E_j=[2^{2^j},\,2^{2^j}+2^j),\qquad j=1,2,\ldots .
\]
Here the mass refers to the sequence $c$, which we choose first. Put
\[
 c_0=1,\qquad
 c_n=2^{-n-2}+\sum_{j\ge1}2^{-j}b_j\ind_{E_j}(n)\quad(n\ge1).
\]
Since $0<c_n\le1/2$ for $n\ge1$, we can recover the weights by
$a_0=A_0=1$, $A_n=A_{n-1}/(1-c_n)$ and $a_n=A_n-A_{n-1}$.
The intervals $E_j$ are disjoint. The part supported on these
intervals has $p$th power sum $\sum_j 2^{-j(p-1)}b_j^p<\infty$ for
every $p>1$. The remaining geometric sequence belongs to $\ell^1$,
so $c\in\ell^p$.
Moreover $(n,2n]$ meets at most one $E_j$, since the start of
$E_{j+1}$ exceeds twice the last index of $E_j$. Thus
\[
 \log\frac{A_{2n}}{A_n}=\sum_{k=n+1}^{2n}-\log(1-c_k)
 \le 2\sum_{k=n+1}^{2n}c_k\le 2.
\]

Consider \eqref{blockc} at length $2^h$. The first block contributes
one. We can omit the terms $2^{-n-2}$ at an additive cost at most
$p/4$ in the block sum. Indeed, the function
$x\mapsto\min\{1,x\}^p$ is $p$-Lipschitz on $[0,\infty)$ and
$\sum_{n\ge1}2^{-n-2}=1/4$. The first block absorbs this error
uniformly in $h$.

Every $E_j$ with $2^j<h$ lies in
the first block. The remaining intervals start at distinct multiples
of $2^h$. If $j\le h\le2^j$, then $E_j$ fits inside one block and
contributes $b_j^p$. If $j>h$, then $E_j$ consists of $2^{j-h}$
whole blocks and contributes $2^{-(j-h)(p-1)}b_j^p$. In each case
the blocks used by different $E_j$ are disjoint. Summing the latter
geometric bound gives
\begin{equation}\label{range}
 \norm{N_a}_{\ell^p\to\ell^p}^{\,p}
 \asymp_p 1+\sup_{h\ge1}\sum_{j:\,j\le h\le2^j} b_j^p .
\end{equation}

Take $b_j=\tfrac12 j^{-1/r}$. The sum in \eqref{range} is bounded
for $p>r$. For
$p=r$ it contains a constant multiple of the harmonic sum from
$\lceil\log_2 h\rceil$ to $h$, which tends to infinity. For $p<r$,
even the terms with $h/2\le j\le h$ give divergence. Replacing $b_j$
by $\tfrac12 j^{-1/r}(1+\log j)^{-2/r}$ makes the sum finite also at
$p=r$, and the sum over $h/2\le j\le h$ still diverges for $p<r$.
Finally $b_j=1/2$ gives the empty set.
\end{proof}

There is a useful distinction here between sequences and analytic
functions. Take $1<r<2$ and the example with exponent range
$(r,\infty)$. Since $2>r$, the matrix is bounded on $\ell^2$.
By \cite[Theorem~1.1]{GS} the same matrix acting on Taylor coefficients
is bounded on every $H^s$, $1<s<\infty$. Yet it is unbounded on
$\ell^p$ for every $1<p\le r$, even though its first column belongs
to each of these spaces.

\subsection{Finite sections and endpoints}
Let $T_d$ denote the leading $d\times d$ section. Extend the first
$d$ weights by zero, and use this extension in $\delta_{j,J}$.
For $1<p<\infty$ one has
\begin{equation}\label{finite}
 \norm{T_d}_{p\to p}^p\asymp_p
 \max_{\substack{1\le J\le d\\J\ \mathrm{dyadic}}}
 \sum_{0\le j<d/J}\delta_{j,J}^p .
\end{equation}
Indeed, put $t=\max_{1\le J\le d}J^{-1}\sum_{n<d}(N_a u_J)_n^p$.
Testing gives $1\le t\le\norm{T_d}_{p\to p}^p$. For $J\le d$ the rows
beyond the section add at most $J$ to the sum, since the extended
weights vanish from $d$ onwards. For $J>d$ at most $d+J$ terms are
nonzero, each at most one. Thus $t\le\tau_p(a)\le2t$ for the extension.
Apply Theorem~\ref{main} and Corollary~\ref{blocktest}, noting that the
block sum is one for $J>d$. Once the partial sums have been formed,
\eqref{finite} uses at most $\sum_{2^h\le d}\lceil d/2^h\rceil=O(d)$
blocks. The test therefore costs a linear number of arithmetic operations at
fixed $p$, counting a real power as one operation.

At the endpoints the situation is simpler. The row sums give
$\norm{N_a}_{\infty\to\infty}=1$. For $0<p\le1$, using the usual
quasi-norm when $p<1$, one has
\[
 \norm{N_a}_{p\to p}^p=\sum_{n\ge0}c_n^p.
\]
The first column gives the lower bound. Subadditivity of the $p$th
power gives the reverse inequality because column $k$ has $p$th power
sum $\sum_{s\ge0}(a_s/A_{s+k})^p\le\sum_s c_s^p$.
This is finite exactly when $a\in\ell^p$. In fact $A_s\ge a_0$ gives
one direction. Conversely $\sum c_s^p<\infty$ implies $\sum c_s<\infty$,
so the product $A_n=a_0\prod_{s=1}^n(1-c_s)^{-1}$ is bounded. Now use
$a_n=A_nc_n$.

\subsection{Testing on decreasing sequences}
Bennett \cite[Problem~7.23, p.~422]{B98} asks when nonnegative
decreasing sequences determine the exact norm of a matrix. See also
Chen, Huang and Shen \cite{CHS}. Write
\[
 \norm{N_a}_{p,\downarrow}
   =\sup\{\norm{N_ax}_p:\norm{x}_p=1,\ x_0\ge x_1\ge\cdots\ge0\}.
\]
Each $u_J$ is decreasing in this sense. Hence Theorem~\ref{main} gives
\begin{equation}\label{cone}
 \tau_p(a)^{1/p}\le \norm{N_a}_{p,\downarrow}
 \le \norm{N_a}_{p\to p}
 \le C_p^{1/p}\norm{N_a}_{p,\downarrow}.
\end{equation}
Equality of the two norms depends on the choice of weights.

\begin{proposition}\label{strict}
Fix $1<p<\infty$. If the weights are nondecreasing, then
$\norm{N_a}_{p,\downarrow}=\norm{N_a}_{p\to p}$.
There are also strictly positive summable weights for which
$\norm{N_a}_{p,\downarrow}<\norm{N_a}_{p\to p}$.
\end{proposition}

\begin{proof}
For nondecreasing weights the entries of each row decrease from
left to right. If $x^*$ denotes the decreasing rearrangement of $|x|$,
then $|N_ax|\le N_ax^*$ by the rearrangement inequality
\cite[Theorem~368]{HLP}. Indeed, in each row one can first put the
largest $n+1$ entries of $|x|$ in that row and then order them
decreasingly. Since $\norm{x^*}_p=\norm{x}_p$, this proves equality.

For strict inequality we isolate the effect of just one row.
Consider the operator
\[
 Tx=\big(x_0,x_1,(x_0+x_2)/2,x_0,x_1,x_2,x_3,\ldots\big).
\]
Its tail is an isometric copy of $x$. Consequently
\[
 \norm{Tx}_p^p=\norm{x}_p^p+|x_0|^p+|x_1|^p+2^{-p}|x_0+x_2|^p .
\]
By positivity, truncation and normalization, $\norm T_{p\to p}^p$
equals one plus the maximum of
\[
 x_0^p+x_1^p+2^{-p}(x_0+x_2)^p
 \quad\text{over}\quad
 x_0,x_1,x_2\ge0,\quad x_0^p+x_1^p+x_2^p=1.
\]
The same reduction holds for the restricted norm, since truncating
after the third coordinate preserves the decreasing constraint.
Both maxima exist by compactness.

The unrestricted maximum exceeds $1$ by testing $(1,0,0)$.
Every maximizer must have $x_1=0$. Indeed, if $0<x_1^p<1$, its
value is a strict convex combination of $1$ and the value obtained
by normalizing the pair $(x_0,x_2)$ alone. If $x_1=1$, the value is
just $1$. Also $x_2>0$ at any maximum, since
\[
 t\longmapsto\frac{1+2^{-p}(1+t)^p}{1+t^p}
\]
has right derivative $p\,2^{-p}>0$ at zero. No maximizing triple
is decreasing. Hence $\norm{T}_{p,\downarrow}<\norm{T}_{p\to p}$.

To approximate $T$ by N\"orlund matrices, take
$a=(1,0,1,M,0,\ldots)$ with $M>0$. The first three rows agree with
those of $T$, and for $n\ge3$,
\[
 (N_ax-Tx)_n=\frac{x_n+x_{n-2}-2x_{n-3}}{M+2}.
\]
Hence $\norm{N_a-T}_{p\to p}\le4/(M+2)$. Both the full and the
restricted norms change by at most this quantity. Strict inequality
therefore holds for all sufficiently large $M$.

Finally fix such an $M$ and replace $a$ by $a+b$ with
$b_n=\delta 2^{-n-1}$, $\delta>0$. Writing $B_n=\sum_{j=0}^n b_j$
and subtracting the row formulas gives
\[
 (N_{a+b}x-N_ax)_n=
 \frac{\sum_{k=0}^n b_{n-k}x_k-B_n(N_ax)_n}{A_n+B_n}.
\]
Since $A_n\ge1$ and $B_n\le\delta$, Minkowski's inequality bounds
the operator norm of the difference by
$\delta(1+\norm{N_a}_{p\to p})$. For small $\delta$ the gap persists and all weights are positive.
\end{proof}

\section{A convolution estimate on the integers}\label{convolution}

We turn to the proof of Theorem~\ref{main}. Fix $1<p<\infty$ and
write $q=p/(p-1)$. We use the sequence forms of H\"older's and
Minkowski's inequalities throughout \cite[\S\S5.4, 5.7]{HLP}.
In the convolution argument norms are taken over $\Z$.
All measures appearing below are nonnegative and finitely supported
on $\Z$. We write $\mu_s=\mu(\{s\})$, so that
\[
  \mu(Q)=\sum_{s\in Q}\mu_s,\qquad
  (\mu*f)(n)=\sum_s\mu_s f(n-s).
\]
In particular $\norm{\mu*f}_p\le\mu(\Z)\norm{f}_p$ by Minkowski's
inequality applied to translates of $f$.

For a dyadic length $v$ let $\D_v$ consist of the intervals $[jv,(j+1)v)$, $j\in\Z$, and set
\[
 F_\mu(v)=\sum_{Q\in\D_v}\mu(Q)^p .
\]
When a sum runs over lengths, those lengths are dyadic.
Fix a dyadic $T$ and let $f$ vanish outside $[0,T)$. For $0\le t<T$,
let $h(t)$ be the smallest dyadic integer strictly greater than $t$.
In particular $h(0)=1$. Set
\begin{equation}\label{weight}
 W_{\mu,T}(t)=\sum_{h(t)\le v\le T}
       \left(\frac{h(t)}{v}\right)^\alpha F_\mu(v),
 \qquad \alpha=\frac{p-1}{2}.
\end{equation}

\begin{theorem}\label{conv}
With these conventions,
\begin{equation}\label{convineq}
 \sum_{n\in\Z}|(\mu*f)(n)|^p
 \ \lesssim_p\ \sum_{0\le t<T} W_{\mu,T}(t)|f(t)|^p .
\end{equation}
The constant is uniform in $T$, $\mu$ and $f$.
\end{theorem}

Why should the shift $t$ be measured at length $h(t)$? If all
nonzero shifts are less than $v$, the translates of one $v$-interval
are contained in that interval and its right neighbour. Splitting
$\mu$ over the $v$-intervals and using the twofold overlap gives
\[
 \norm{\mu*f}_p^p\le 2^{p-1}\sum_{Q\in\D_v}
      \norm{(\mu|_Q)*f}_p^p\le 2^{p-1}F_\mu(v)\norm f_p^p
 \qquad\text{if } \operatorname{supp}f\subset[0,v).
\]
This proves the required estimate when $h(t)=v$ throughout the
support of $f$. One might therefore try to replace $W_{\mu,T}(t)$
in \eqref{convineq} by its first term $F_\mu(h(t))$. The following
calculation shows the difficulty with that choice.

\subsection{Why larger intervals occur in the weight}
Let $T=2^k\ge4$, $\mu=T^{-1}\ind_{[0,T)}$ and
$f(t)=1/(t+1)$ for $0\le t<T$, with $f=0$ elsewhere. For each dyadic
$v\le T$, the $T/v$ nonempty blocks have mass $v/T$, so
$F_\mu(v)=(v/T)^{p-1}$. On the other hand, for $T/2\le n<T$,
\[
 (\mu*f)(n)=\frac1T\sum_{j=1}^{n+1}\frac1j
       \ge\frac{\log(T/2)}{T}.
\]
Since $h(t)\le 2(t+1)$, we get
\begin{align*}
 \norm{\mu*f}_p^p
 &\ge \tfrac12 T^{1-p}\big(\log(T/2)\big)^p,\\
 \sum_{0\le t<T}F_\mu(h(t))|f(t)|^p
 &\le 2^{p-1}T^{1-p}\sum_{j=1}^T\frac1j
 \le 2^{p-1}T^{1-p}(1+\log T).
\end{align*}
The quotient grows at least as fast as $(\log T)^{p-1}$.
Contributions from many different lengths add in the same rows.
In \eqref{weight} the larger intervals allow for this accumulation,
while their geometric factors remain summable.

\subsection{From convolution to the matrix}

\begin{proof}[Proof of Theorem~\ref{main} assuming Theorem~\ref{conv}]
The lower bound follows from \eqref{window}. For the upper bound
take $\tau_p(a)<\infty$ and $0\le x\in\ell^p$. It suffices to obtain
an estimate on the rows $0,\ldots,M$ independent of $M$.
Starting with $r_0=0$, choose $r_{i+1}$ to be the first index
after $r_i$ and at most $M$ for which $A_{r_{i+1}}\ge2A_{r_i}$.
When there is no such index, end the construction with $M+1$.
Thus the intervals $Q_i=[r_i,r_{i+1})$ partition $[0,M+1)$ and
\begin{equation}\label{doubling}
 A_{r_i}\le A_n<2A_{r_i}\quad(n\in Q_i),\qquad
 A_{r_{i+b}}\ge2^b A_{r_i}
\end{equation}
whenever the block $Q_{i+b}$ exists. No restriction is placed on
the size of a jump at $r_{i+1}$.

Fix an integer $b\ge0$. Pair the coefficients in $Q_i$ with the rows in $Q_{i+b}$
for every admissible $i$. Put
\[
 J_i=[r_i,r_{i+b+1}),\qquad
 \mu_i(s)=\frac{a_s}{A_{r_i}}\ind_{Q_i}(s),
\]
with $\mu_i$ zero off $Q_i$, and let $T_i$ be the smallest dyadic
integer at least $|J_i|$. Our first claim is that for each
fixed dyadic length $v$ we have
\begin{equation}\label{load}
 \sum_{i:\,T_i\ge v} F_{\mu_i}(v)
         \ \lesssim_p\ (b+1)\tau_p(a).
\end{equation}

For each $S\in\D_v$ meeting $Q_i$ mark the last point $t$ of
$S\cap Q_i$. Then
\[
 \mu_i(S)\le \frac{A_t-A_{t-v}}{A_{r_i}}
       \le 2(N_a u_v)_t\le 2(N_a u_{2v})_n
       \qquad(t\le n<t+v).
\]
The middle inequality uses \eqref{doubling}, and the last uses
$n-2v\le t-v$ and $A_n\ge A_t$. We may therefore average the
$p$th power over the $v$ points starting at $t$.

To count how often a given $n$ occurs in these averages, consider
the marks in $(n-v,n]$. For any fixed residue class of $i$ modulo
$b+1$, the intervals $J_i$ are disjoint. Those with $T_i\ge v$
have length greater than $v/2$. At most three can meet $(n-v,n]$,
since otherwise two complete intervals of length greater than $v/2$
would fit in it. Each contributes at most two marks, one per
$v$-interval meeting $(n-v,n]$. Hence the multiplicity is at most
$6(b+1)$. Summing the averages gives
\[
 \sum_{i:\,T_i\ge v} F_{\mu_i}(v)
 \le \frac{2^p\,6(b+1)}{v}\norm{N_a u_{2v}}_p^p ,
\]
which proves \eqref{load}.

Denote by $y_b$ the sum of the terms belonging to the fixed value
of $b$, extended by zero to the other rows. For $n\in Q_{i+b}$,
\[
 y_b(n)=\frac1{A_n}\sum_{\substack{s\in Q_i\\s\le n}}a_s x_{n-s}
 \le 2^{-b}\big(\mu_i*(x\ind_{[0,T_i)})\big)(n)
\]
because $0\le n-s<|J_i|$. The row blocks are disjoint for fixed $b$.
Applying \eqref{convineq} separately on these blocks yields
\[
 \norm{y_b}_p^p\lesssim_p 2^{-bp}
       \sum_{k\ge0}x_k^p\sum_{i:\,T_i>k}W_{\mu_i,T_i}(k).
\]
For each $k$ the last sum equals
\[
 \sum_{v\ge h(k)}
 \left(\frac{h(k)}{v}\right)^\alpha
 \sum_{i:\,T_i\ge v}F_{\mu_i}(v)
 \ \lesssim_p\ (b+1)\tau_p(a)
\]
by \eqref{load} and $\alpha>0$. Each summand of $N_ax$ in the
chosen rows belongs to exactly one $y_b$. Consequently
\[
 \norm{\ind_{[0,M+1)}N_ax}_p
 \le\sum_{b\ge0}\norm{y_b}_p
 \lesssim_p \tau_p(a)^{1/p}\norm{x}_p
        \sum_{b\ge0}2^{-b}(b+1)^{1/p}.
\]
The series converges. Letting $M$ tend to infinity proves
\eqref{normbound}.
\end{proof}

\section{How many nested intervals can contribute?}\label{reduction}

For the proof of Theorem~\ref{conv} we use the partitions $\D_v$,
$1\le v\le 2T$, translated at every length by the same integer.
Intervals in this grid are disjoint or nested. An ancestor of $Q$
is a grid interval containing $Q$, possibly $Q$ itself. When we
work inside a single interval $P$, only ancestors inside $P$ are used.

\subsection{Two comparisons}
For each grid interval $Q$ with $\mu(Q)>0$ let $K_\mu(Q)$ be the
least $K$ such that every ancestor $U$ satisfies
\begin{align}
 \frac{\mu(U)}{\mu(Q)}&\le K\left(\frac{|U|}{|Q|}\right)^{1/2},
                  \label{growth}\\
 \frac1{\mu(U)}\sum_{\substack{S\subseteq U\\ |S|=|Q|}}\mu(S)^{1+\alpha}
       &\le K\,\mu(Q)^\alpha . \label{moment}
\end{align}
In sums of this kind $S$ always belongs to the grid. The first
comparison limits how fast the mass can grow along a chain.
The second compares the mass of $Q$ with the masses of other
intervals of the same length. In particular, it will bound the
mass of an interval centred at a translated point. Both comparisons
are invariant under multiplication of $\mu$ by a positive constant.
Taking $U=Q$ shows $K_\mu(Q)\ge1$. We chose the exponent $1/2$ in
\eqref{growth} for two reasons. It gives the same geometric decay as
in \eqref{weight} in the next proof. In Section~\ref{finish} the
square root bound rules out linear growth along a long chain.

\begin{lemma}\label{budget}
For $v=2h(t)$, $0\le t<T$ and $R\ge1$,
\begin{equation}\label{bad}
 \sum_{\substack{|Q|=v,\ \mu(Q)>0\\K_\mu(Q)\ge R}}\mu(Q)^p
 \ \lesssim_p\ R^{-\min\{p-1,2\}}W_{\mu,T}(t)
\end{equation}
uniformly in the translation of the grid.
\end{lemma}

\begin{proof}
Written explicitly, $K_\mu(Q)$ is the larger of the two maxima
\[
 \max_{U\supseteq Q}\left(\frac{v}{|U|}\right)^{1/2}
                   \frac{\mu(U)}{\mu(Q)}
 \quad\text{and}\quad
 \max_{U\supseteq Q}
 \frac{\sum_{S\subseteq U,\,|S|=v}\mu(S)^{1+\alpha}}
      {\mu(U)\mu(Q)^\alpha},\qquad v=|Q|.
\]
It suffices to bound the sum in \eqref{bad} separately for the
intervals where each maximum reaches the threshold.

Raise the first maximum to the power $p-1$, bound
the maximum by a sum and use $\alpha=(p-1)/2$. The sum of $\mu(Q)^p$
over intervals for which this maximum is at least $R$ is at most
\begin{align*}
 R^{1-p}\sum_{v\le u\le2T}(v/u)^\alpha
 \sum_{|U|=u}\mu(U)^{p-1}\sum_{\substack{Q\subseteq U\\|Q|=v}}\mu(Q)
 =R^{1-p}\sum_{v\le u\le2T}(v/u)^\alpha\sum_{|U|=u}\mu(U)^p .
\end{align*}
Each translated interval of length $u$ meets at most two standard
ones, and conversely. Hence $\sum_{|U|=u}\mu(U)^p\le 2^p F_\mu(u)$.
Also $F_\mu(2T)\le 2^{p-1}F_\mu(T)$. Since $v=2h(t)$, this gives
the bound $C_p R^{1-p} W_{\mu,T}(t)$.

For \eqref{moment} let $g$ be constant with value $\mu(Q)^\alpha$
on each interval $Q$ of length $v$. Let $\M g$ be the maximum of
its $\mu$-averages over the ancestors of $Q$ of positive mass, with
value zero if there is none. We use the finite form of Doob's
$L^2$ inequality \cite[\S14.11]{Williams}. Here is the full argument.
The maximal intervals with average greater than $\lambda>0$ are
disjoint and cover $\{\M g>\lambda\}$. Thus
\[
 \lambda\mu\{\M g>\lambda\}
       \le\int_{\{\M g>\lambda\}} g\,d\mu .
\]
Integrating in $\lambda$ and applying Cauchy--Schwarz gives
\[
 \int(\M g)^2\,d\mu\le2\int g\,\M g\,d\mu
 \le 2\norm{g}_{L^2(\mu)}\norm{\M g}_{L^2(\mu)} .
\]
On an interval $Q$ of length $v$ and positive mass, the second
maximum is $\M g/g$. Since $1+2\alpha=p$, we have
$\int_Q g^2\,d\mu=\mu(Q)^p$. The sum over all such $Q$ with
$\M g/g\ge R$ is therefore
\[
 \int_{\{\M g\ge Rg\}}g^2\,d\mu
 \le 4R^{-2}\int g^2\,d\mu
 =4R^{-2}\sum_{|Q|=v}\mu(Q)^p .
\]
The same grid comparison as above finishes the proof.
\end{proof}

\subsection{The depth estimate}
Suppose we mark some intervals in a grid inside $P$. The depth of
$n\in P$ is the number of marked intervals containing $n$. We want
a bound for a convolution restricted to points of large depth.
The next lemma is the main step of the paper. Its measure $\sigma$
will be a normalized restriction of $\mu$ to $P$.

\begin{lemma}[Depth estimate]\label{depth}
Let $P$ belong to the fixed translated dyadic grid, let $\sigma$ be
a probability measure supported on $P$ and let $\F$ be a family of
intervals of this same grid contained in $P$, each of positive
$\sigma$-mass. Suppose that
\begin{enumerate}
\item[\rm(i)] $K_\sigma(Q)\le K$ for every $Q\in\F$, with ancestors
taken inside $P$,
\item[\rm(ii)] on every nested chain in $\F$, at most two members have
mass in $[m,2m)$, for each $m>0$.
\end{enumerate}
For $H\ge1$ an integer put
\[
 E_H=\{n\in P:\#\{Q\in\F:n\in Q\}\ge H\}.
\]
If $f$ is a nonzero finitely supported sequence on $\Z$, $0<\epsilon\le1$
and $\norm{\ind_{E_H}(\sigma*f)}_p\ge\epsilon\norm f_p$, then
\begin{equation}\label{depthbound}
 H\le C_p\big(1+\log K+\log(1/\epsilon)\big)^{C_p}.
\end{equation}
\end{lemma}

In particular the fraction of the norm that can occur at depth $H$
decays faster than any power of $H$ for fixed $K$. We first explain
why this is enough. Sections~\ref{selection} and~\ref{finish} prove
the lemma.

\begin{proof}[Proof of Theorem~\ref{conv} assuming Lemma~\ref{depth}]
We can take $f\ge0$. We use an elementary finite version of averaging
over translated dyadic grids, as in \cite[\S2.C]{Hy}. Fix a grid
and in the convolution sum retain
a pair $n=s+t$ only if $s,n$ belong to the same grid interval of
length $2h(t)$. Denote the resulting function by $g$. Among the $2T$
integer translations $0,\ldots,2T-1$ of the grid, a proportion
$1-t/(2h(t))\ge1/2$ retain this pair. Thus $\mu*f$ is at most twice
the average of these functions $g$. By Minkowski's inequality it
suffices to prove the desired bound for each fixed grid.

\smallskip
\noindent\emph{Grouping comparable masses.}
Give each positive interval $Q$ the two integer labels $l,j$ defined by
\[
 2^l\le K_\mu(Q)<2^{l+1},\qquad 2^j\le\mu(Q)<2^{j+1}.
\]
Fix $l\ge0$. For every $j$ take the maximal intervals with this pair
of labels, and let $\R_l$ be the union of the resulting families over
$j$. Assign each $Q$ with first label $l$ to its unique largest
ancestor $P$ with the same two labels. This $P$ belongs to $\R_l$.
For any $P\in\R_l$ let $f_P$ be the restriction of $f$ to the shifts
$t$ for which at least one interval assigned to $P$ has length $2h(t)$.
The contribution assigned to $P$ is bounded pointwise by
\[
 Y_P=\ind_P\big((\mu|_P)*f_P\big).
\]
Indeed, both $s$ and $n$ are in the interval assigned to $P$, and a
given pair $(s,t)$ was retained at just one length.

For a fixed $t$, each $P$ using $t$ has a witnessing interval $Q$
of length $2h(t)$ with $\mu(P)<2\mu(Q)$. Distinct $P$ have distinct
witnesses, since the assignment is unique. Apply Lemma~\ref{budget} with
$R=2^l$. Multiplying by $f(t)^p$ and summing in $t$ gives,
with $\kappa=\min\{p-1,2\}$,
\begin{equation}\label{rootcost}
 \sum_{P\in\R_l}\mu(P)^p\norm{f_P}_p^p
 \lesssim_p 2^{-\kappa l}\sum_t W_{\mu,T}(t)f(t)^p .
\end{equation}

\smallskip
\noindent\emph{Summing the nested contributions.}
For each $P\in\R_l$ apply Lemma~\ref{depth} to
$\sigma=\mu|_P/\mu(P)$ and the members of $\R_l$ contained in $P$,
including $P$. Restricting the ancestors to $P$ can only improve
\eqref{growth} and \eqref{moment}, so $K=2^{l+1}$ suffices.
Along a chain there is at most one maximal interval for each fixed
pair of labels. A mass range of ratio two meets at most two consecutive
dyadic mass ranges, even after normalization. This proves~{\rm(ii)}.

For $n\in P$ write
\[
 d_P(n)=\#\{Q\in\R_l:n\in Q\subseteq P\}.
\]
At a fixed $n$, if $P'\subsetneq P$ are in the chain, then
$d_{P'}(n)<d_P(n)$, because the larger count includes $P$.
Consequently, for fixed $H$ the functions
$\ind_{\{d_P=H\}}Y_P$, $P\in\R_l$, have disjoint supports.
Solving \eqref{depthbound} for $\epsilon$ and also using the elementary
convolution bound gives
\begin{equation}\label{decay}
 \norm{\ind_{\{d_P=H\}}Y_P}_p
 \le \min\{1,\exp(C_p(1+l)-c_pH^{c_p})\}\,\mu(P)\norm{f_P}_p .
\end{equation}
Here $c_p>0$. If the left side is positive, one applies the lemma
with $\epsilon$ equal to its ratio to $\mu(P)\norm{f_P}_p$, since
$\{d_P=H\}\subseteq\{d_P\ge H\}$.

The sum over $H$ of the minimum in \eqref{decay} is at most
$C_p(1+l)^{C_p}$. Indeed, count one for each $H$ with
$c_p H^{c_p}\le2C_p(1+l)$ and sum $\exp(-c_pH^{c_p}/2)$ thereafter.
By disjointness for fixed $H$, followed by Minkowski's inequality
in $H$ and $l$, we obtain
\begin{align*}
 \norm{g}_p
 &\le \sum_{l\ge0}\sum_{H\ge1}
       \left(\sum_{P\in\R_l}\norm{\ind_{\{d_P=H\}}Y_P}_p^p\right)^{1/p}\\
 &\lesssim_p \sum_{l\ge0}(1+l)^{C_p}
       \left(\sum_{P\in\R_l}\mu(P)^p\norm{f_P}_p^p\right)^{1/p}\\
 &\lesssim_p \left(\sum_t W_{\mu,T}(t)f(t)^p\right)^{1/p}
       \sum_{l\ge0}(1+l)^{C_p}2^{-\kappa l/p},
\end{align*}
where the last line uses \eqref{rootcost}. The series converges.
\end{proof}

\section{Two facts about arithmetic progressions}\label{additive}

The proof of Lemma~\ref{depth} will lead to many pairs of integers
$(i,j)$ but relatively few values of $j-i$. The first lemma below
extracts a large set of first coordinates in a generalized arithmetic
progression. The second describes how the number of nearby points in
such a progression changes with the radius. These are the only facts
about progressions used later.

A \emph{generalized arithmetic progression} in $\Z$ is a set
\begin{equation}\label{gap}
 \Pi=\{y_0+\ell(z):z\in\Z^d,\ 0\le z_i<n_i\},
 \qquad \ell(z)=t_1z_1+\cdots+t_dz_d ,
\end{equation}
where $y_0,t_i$ are integers and $n_i$ are positive integers. Its rank
is $d$. It is \emph{proper} when the displayed parametrization is
one-to-one. In that case $|\Pi|=\prod_i n_i$. A singleton is allowed
and has rank zero. For finite sets of integers $A,B$ we use
$A\pm B=\{a\pm b:a\in A,b\in B\}$ and $kA=A+\cdots+A$ with $k$
summands. Background on these notions can be found in
\cite[Chapters~2 and~3]{TV}.

\subsection{Many pairs with few differences}
\begin{lemma}\label{graph}
Let $N\ge1$ and $A\ge2$ be real numbers. Suppose that a bipartite
graph with finite vertex sets $I,J\subset\Z$ has at least $N^2/A$
edges, and that
\[
 |I|,\quad |J|,\quad
 |\{j-i:(i,j)\text{ is an edge}\}|\ \le AN .
\]
There exist $I_0\subset I$ and a proper progression $\Pi$ containing
$I_0$ such that
\begin{equation}\label{graphout}
 |I_0|\ge Ne^{-L},\qquad |\Pi|\le Ne^L,\qquad \rank\Pi\le L,
 \qquad L=C_0(1+\log A)^{C_0},
\end{equation}
where $C_0$ is an absolute constant.
\end{lemma}

\begin{proof}
We first find a large subset $X$ of $I$ for which $|X-X|$ is small.
This is the graph argument of Balog--Szemer\'edi--Gowers type.
We give the details, using the common-neighbour selection in
Fox and Sudakov \cite[Lemma~5.1 and \S5.1]{FS}.

Write $\Delta$ for the set of edge differences and $\delta$ for the
fraction of pairs in $I\times J$ that are edges. Then
\[
 \delta\ge A^{-3},\qquad |I|,|J|\ge N/A^2 .
\]
Call an ordered pair in $I^2$ bad if it has fewer than
$\delta^2|J|/128$ common neighbours. For a uniformly chosen vertex
of $J$, let $U$ be its neighbourhood and let $Z$ count the bad
pairs in $U^2$. By Cauchy--Schwarz,
$\mathbb E|U|^2\ge(\mathbb E|U|)^2=\delta^2|I|^2$.
A bad pair is in $U^2$ with probability at most $\delta^2/128$,
so $\mathbb EZ\le\delta^2|I|^2/128$. Some choice therefore satisfies
\[
 |U|^2-64Z\ge\tfrac12\delta^2|I|^2 .
\]
Remove from $U$ the vertices with more than $|U|/4$ bad partners in
$U$. At most $4Z/|U|\le |U|/16$ are removed. Write $X$ for the set
left. Any $x,y\in X$ have at least $|U|/2$ common good partners in $U$.

If $(x,y)$ is good, each common neighbour $j$ gives a distinct
representation $x-y=(j-y)-(j-x)$ in $\Delta-\Delta$. Thus the set $\Delta'$ of
differences of good pairs has size at most $128|\Delta|^2/(\delta^2|J|)$.
For $x,y\in X$, each common good partner $z$ gives a representation
$x-y=(x-z)-(y-z)$ in $\Delta'-\Delta'$, again distinct as $z$ varies. Counting
ordered pairs gives
\[
 |X-X|\le\frac{2|\Delta'|^2}{|U|}\le A^{C_1}|X|,\qquad
 |X|\ge A^{-C_1}N
\]
for an absolute $C_1$. Here we used $|U|\ge\delta|I|/\sqrt2$ and
$|X|\ge3|U|/4$.

We now use two theorems from additive combinatorics. By Sanders's
Bogolyubov--Ruzsa theorem \cite[Theorem~1.1]{Sanders} applied to
$X,-X$, the set $2X-2X$ contains a proper symmetric progression
$P_0$ of rank at most $C_2(1+\log A)^{C_2}$ and size at least
\[
 |P_0|\ge |X|\exp\big(-C_2(1+\log A)^{C_2}\big).
\]
Indeed $|X+(-X)|\le A^{C_1}\min\{|X|,|-X|\}$, and the subgroup in
the coset progression furnished by that theorem is trivial in $\Z$.
We next use Ruzsa's extension of Pl\"unnecke's inequality
\cite[Corollary~6.29]{TV}. For finite nonempty $U,V\subset\Z$,
$|U+V|\le K|U|$ implies $|nV-mV|\le K^{n+m}|U|$ for all positive
integers $n,m$. Petridis states this result in
\cite[Theorem~1.2, p.~722]{Petridis} and gives a short proof in
\cite[\S3, p.~727]{Petridis}. Taking $U=-X$, $V=X$, $K=A^{C_1}$,
$n=3$ and $m=2$, and using $P_0\subseteq 2X-2X$, we obtain
\[
 |X+P_0|\le |3X-2X|\le A^{5C_1}|X|.
\]
To pass from a progression in $2X-2X$ to one meeting $X$, count the
$|X||P_0|$ representations of sums in $X+P_0$. Some integer $y$ has
at least $|P_0|/A^{5C_1}$ representations. Take $\Pi=y-P_0$ and
$I_0=X\cap\Pi$. Since $|\Pi|\le |X+P_0|$ and $|X|\le AN$, enlarging
the absolute constant in \eqref{graphout} proves all three assertions.
\end{proof}

We will apply the lemma with $A$ growing as a power of the depth
$H$. This is why the dependence of the rank on $\log A$ matters.
A rank bound proportional to a large power of $A$ would give no
useful constraint on $H$.

\subsection{Counting at different lengths}
In an ordinary progression of length $n$ and step $t>0$, the number
of distinct differences of absolute value at most $u$ is
$1+2\min\{n-1,\lfloor u/t\rfloor\}$. It starts at one, grows
roughly linearly, and then stays constant. In higher rank we need
a bound on the number of such ranges in terms of the rank alone.

In \eqref{gap} discard factors with $n_i=1$, renumber the remaining
coordinates from $1$ to $d$, and put
\[
 \mathcal B=\prod_{i=1}^d[-(n_i-1),n_i-1],\qquad
 b_\Pi(u)=\#\{z\in \mathcal B\cap\Z^d:|\ell(z)|\le u\}\quad(u\ge1).
\]
We count integer vectors, even when two of them give the same
integer under $\ell$. Properness on the original box need not imply
properness on its difference box.

\begin{lemma}\label{shape}
The dyadic lengths $u\ge1$ split into at most $2(d+1)$ consecutive
ranges. On each range there exist a number $c>0$ and an exponent
$\theta\in\{0,1\}$ such that
\begin{equation}\label{shapeeq}
 e^{-C(d+1)^2}cu^\theta\le b_\Pi(u)
                  \le e^{C(d+1)^2}cu^\theta .
\end{equation}
Here $C$ is absolute, and $c,\theta$ may depend on the range.
\end{lemma}

\begin{proof}
We give a lattice argument, including the volume comparison. For
the general relation between progressions, lattices and convex sets,
see \cite[Chapter~3]{TV}. Extend $\ell$ linearly to $\mathbb R^d$.
As $u$ increases the real spans of the integer points of
\[
 K_u=\mathcal B\cap\{z:|\ell(z)|\le u\}
\]
are nested. Every strict change increases the dimension. There are
therefore at most $d+1$ ranges with fixed span. A zero span gives
$b_\Pi(u)=1$.

Fix a range with span $V$ of dimension $j>0$. Write
$B_u=K_u\cap V$ and $\Lambda=V\cap\Z^d$. As $V$ is spanned by integer
vectors, $\Lambda$ is a lattice in $V$. Denote the $j$-dimensional
volume of a fundamental region by $\det\Lambda$. We claim that
\begin{equation}\label{tiles}
 \frac{b_\Pi(u)}{(j+1)^j}\le
 \frac{\operatorname{vol}_j(B_u)}{\det\Lambda}
 \le (2j+2)^j b_\Pi(u).
\end{equation}
Choose $j$ independent lattice vectors in $B_u$ for the smallest $u$
of the range. They generate a sublattice $\Lambda_0$ of finite index,
say $\iota$, in $\Lambda$. Their half-open fundamental parallelepiped is
contained in $jB_u$ by symmetry and convexity. Its volume is
$\iota\det\Lambda$. For each of the $\iota$ cosets of $\Lambda_0$ in $\Lambda$,
its translates based at the points of the coset tile $V$.

In any such tiling the tiles based in $B_u$ lie in $(j+1)B_u$.
Conversely all tiles meeting $B_u$ have base points in $(j+1)B_u$.
Comparing volumes and adding over the $\iota$ tilings gives
\[
 b_\Pi(u)\det\Lambda\le (j+1)^j\operatorname{vol}_j(B_u),
 \qquad
 \operatorname{vol}_j(B_u)\le\#((j+1)B_u\cap\Lambda)\det\Lambda .
\]
For the last count split the points into residue classes modulo
$(2j+2)\Lambda$. In each class subtract a fixed point of that class
and divide by $2j+2$. This gives an injection into $B_u\cap\Lambda$,
because $B_u$ is symmetric and convex. There are $(2j+2)^j$ classes.
This proves \eqref{tiles}.

It remains to estimate the volume cut out by the slab
$|\ell|\le u$ in $B=\mathcal B\cap V$. Put $M=\max_{z\in B}|\ell(z)|$.
If $M=0$ the volume is constant. Otherwise, write $S(t)$ for the
$(j-1)$-dimensional volume of $B\cap\{\ell=t\}$. For $|t|\le M$,
taking midpoints with one point at height $-t$ gives
$S(t)\le 2^{j-1}S(0)$. For $|t|\le M/2$, joining the central section
to a point at height $M$ or $-M$ gives $S(t)\ge 2^{1-j}S(0)$.
For $j=1$ a nonempty section has zero-dimensional volume one.
Integrating the parallel sections, with the same conversion from
height to distance in numerator and denominator, gives
\[
 2^{-2j}\min(1,u/M)\le
 \frac{\operatorname{vol}_j(B_u)}{\operatorname{vol}_j(B)}
 \le 2^{2j}\min(1,u/M).
\]
Split the range once at $M$ if necessary and use \eqref{tiles}.
The factors in \eqref{tiles} and the preceding display are bounded by
$\exp(C(d+1)^2)$. This proves \eqref{shapeeq}.
\end{proof}

We record two simple ways to use $b_\Pi$. A subset of $\Pi$ of
diameter at most $u$ has at most $b_\Pi(u)$ elements. Indeed, subtract
the coordinate vector of one fixed element from those of all the
others, including itself. In the converse direction, for $I_0\subset\Pi$
one has
\begin{equation}\label{box}
 |I_0|\,b_\Pi(u)\le 3^d|\Pi|\,
          \sup_{k\in\Z}\#\{i\in I_0:|i-k|\le u\}.
\end{equation}
To see this, add to the coordinate vector of each $i\in I_0$ every
vector counted by $b_\Pi(u)$. The enlarged box has at most
$3^d|\Pi|$ integer points. For a fixed sum vector $z$, all possible
$i$ lie within $u$ of $y_0+\ell(z)$, and each $i$ determines the added
vector. Counting these pairs gives \eqref{box}.

\subsection*{How the count enters the depth estimate}
Return to Lemma~\ref{depth}. At a point of $E_H$, follow the marked
intervals from largest to smallest and stop at the $H$th one.
If its mass is $m_H$, a probability measure distributed uniformly
over intervals of this mass would occupy $N=1/m_H$ intervals.
This suggests the scale for Lemma~\ref{graph}.

The difficulty is that the stopping intervals may have different
lengths and very different masses. In Section~\ref{selection} we
choose one length at which enough of the convolution can be counted.
In Section~\ref{finish} we turn the count into a graph with at least
$N^2/A$ edges and at most $AN$ differences, where $A$ grows at most
as a power of $2HK/\epsilon$. Lemma~\ref{graph} then gives one
progression. By counting its points at all earlier lengths, we can
use Lemma~\ref{shape} to bound the number of intervals in the chain.

\section{Selecting one length from many stopping intervals}\label{selection}

We begin the proof of Lemma~\ref{depth}. By positivity and homogeneity
we may take $f\ge0$, $\norm f_p=1$. Put $g=\sigma*f$. Then
\begin{equation}\label{start}
 \norm{\ind_{E_H}g}_p\ge\epsilon,\qquad \norm g_p\le1.
\end{equation}
For $n\in E_H$ list the first $H$ marked intervals containing $n$,
in order from largest to smallest,
\[
 Q_1(n)\supsetneq\cdots\supsetneq Q_H(n).
\]
Write $v_j(n)=|Q_j(n)|$, $m_j(n)=\sigma(Q_j(n))$ and
$v(n)=v_H(n)$. We call $Q_H(n)$ the stopping interval of $n$.

The distinct stopping intervals are disjoint. In fact, a stopping
interval has precisely $H-1$ strict marked ancestors. If it strictly
contained another stopping interval, the latter would have at least
$H$ such ancestors. This observation will let us add estimates for
stopping intervals of different lengths.

\subsection{Keeping pairs with comparable masses}
Write $I(s,u)=\{x\in\Z:|x-s|\le u\}$. In the sum
$g(n)=\sum_{s+t=n}\sigma_s f(t)$ with $n\in E_H$, we want to keep
enough pairs so that the mass near $s$ at each length $v_j(n)$ is
comparable to $m_j(n)$. We also need to prevent a single large value
of $f$ from dominating a later count of pairs.

Fix $B\ge2$ for the moment. Retain the pairs $(s,t)$ with
$\sigma_s f(t)>0$, $n=s+t\in E_H$, satisfying
\begin{align}
 f(t)^p&\le B g(n)^p, \label{cap}\\
 \sigma(I(s,v_j(n)))&\le Bm_j(n) &&(1\le j\le H), \label{upper}\\
 \sigma(Q_j(n)-t)&\ge m_j(n)/B &&(1\le j\le H). \label{lower}
\end{align}
Here $Q-t=\{x-t:x\in Q\}$. Notice that $Q_j(n)-t$ contains $s$ and
is contained in $I(s,v_j(n))$. Hence the last two conditions give
both upper and lower bounds on the mass of this centred interval.

\begin{lemma}\label{keep}
One can choose $2\le B\le(2HK/\epsilon)^{C_p}$ so that
\begin{equation}\label{retained}
 \sum_{(s,t)\ {\rm retained}}\sigma_s f(t)^p\ge(\epsilon/2)^p .
\end{equation}
\end{lemma}

\begin{proof}
For any set of pairs under consideration, let $d(n)$ be the sum of
$\sigma_s$ over its pairs with $s+t=n$. H\"older's inequality gives
\begin{equation}\label{discard}
 \left(\sum_{s+t=n}^{*}\sigma_s f(t)\right)^p
 \le d(n)^{p-1}\sum_{s+t=n}^{*}\sigma_s f(t)^p,
\end{equation}
where the stars denote the chosen set. The sums on the right, without
the factor $d(n)^{p-1}$, total at most
$\sum_s\sigma_s\sum_t f(t)^p=1$. Thus the contribution of the chosen pairs
has $\ell^p$ norm at most $(\sup_n d(n))^{1/q}$.

\smallskip
\noindent\emph{Failure of \eqref{cap}.}
On this set $f(t)>B^{1/p}g(n)$. For $g(n)>0$, summing over the
corresponding sources gives $B^{1/p}g(n)d(n)\le g(n)$.
When $g(n)=0$ there is no positive pair. The norm lost here is
therefore at most $B^{-1/(pq)}$.

\smallskip
\noindent\emph{Failure of \eqref{upper}.}
Fix $n,j$ and put $u=v_j(n)$. Let $\nu_i$ be the mass of the $i$th
grid interval of length $u$, indexing from left to right and setting
the masses outside $P$ to zero. If $s$ belongs to this interval,
$I(s,u)$ lies in its union with its two neighbours. Thus
\begin{align*}
 \sum_s\sigma_s\,\sigma(I(s,u))^\alpha
 &\le\sum_i \nu_i(\nu_{i-1}+\nu_i+\nu_{i+1})^\alpha\\
 &\lesssim_p\sum_i \nu_i^{1+\alpha}
 \le C_p K\,m_j(n)^\alpha .
\end{align*}
For the second inequality, expand the power up to a constant and use
$\sum_i \nu_i \nu_{i\pm1}^\alpha\le\sum_i \nu_i^{1+\alpha}$ by H\"older.
The last inequality is \eqref{moment} with $Q=Q_j(n)$, $U=P$ and
$\sigma(P)=1$. On the failure set the factor
$\sigma(I(s,u))^\alpha$ exceeds $B^\alpha m_j(n)^\alpha$.
Adding over the $H$ choices of $j$ gives $d(n)\le C_p HK B^{-\alpha}$.

\smallskip
\noindent\emph{Failure of \eqref{lower}.}
This time fix $t$ instead of $n$. Select the maximal marked intervals
$Q$ with $\sigma(Q-t)<\sigma(Q)/B$. They are disjoint and every
failure for this $t$ has $s$ in one of their translates $Q-t$.
The total mass of these sources is at most
\[
  \sum_Q\sigma(Q-t)\le B^{-1}\sum_Q\sigma(Q)\le B^{-1}.
\]
Multiply by $f(t)^p$ and sum in $t$. By \eqref{discard} with
$d(n)\le1$, the lost norm is at most $B^{-1/p}$.

Combining the three bounds, the discarded terms have norm at most
\[
 B^{-1/(pq)}+(C_p HK B^{-\alpha})^{1/q}+B^{-1/p}.
\]
Since $\alpha>0$, a sufficiently large power of $2HK/\epsilon$ makes
this at most $\epsilon/2$. By \eqref{start} the retained convolution
has norm at least $\epsilon/2$. Applying \eqref{discard} to the
retained pairs with $d(n)\le1$ proves \eqref{retained}.
\end{proof}

\subsection{Two sums sharing the same summand}
The lengths $v(n)$ may vary over an arbitrarily large set. Choosing
one by averaging over the possible lengths would make the bound
depend on the number of lengths. Instead we order two sums with a
common $s$ by the sizes of their stopping intervals.

Set $w_s(n)=f(n-s)^p$ if $(s,n-s)$ is retained, and
$w_s(n)=0$ otherwise. Let $\Omega_n=\{s:w_s(n)>0\}$. Put
\[
 \lambda=\frac{(\epsilon/2)^{2p}}{2B}.
\]
We claim there is $n_0\in E_H$ for which
\begin{equation}\label{common}
 \sum_{s\in\Omega_{n_0}}\sigma_s
 \sum_{\substack{n'\in E_H\\v(n')\le v(n_0)}}w_s(n')
 \ \ge\ \lambda .
\end{equation}
Indeed, for each fixed $s$ at least half the weight of the ordered
pairs $(n,n')$ has $v(n')\le v(n)$, since interchanging $n,n'$ preserves
the product and ties are included. Thus, by Cauchy--Schwarz for the
probability measure $\sigma$ and Lemma~\ref{keep},
\begin{align*}
 \sum_s\sigma_s\!
 \sum_{\substack{n,n'\in E_H\\v(n')\le v(n)}}w_s(n)w_s(n')
 &\ge\frac12\sum_s\sigma_s\left(\sum_n w_s(n)\right)^2\\
 &\ge\frac12\left(\sum_s\sigma_s\sum_n w_s(n)\right)^2
 \ge \tfrac12(\epsilon/2)^{2p}.
\end{align*}
On the other hand $w_s(n)\le Bg(n)^p\ind_{\Omega_n}(s)$ by
\eqref{cap}. The left side is therefore at most $B\sum_n g(n)^p$
times the largest left side of \eqref{common} as $n_0$ varies.
Now $\sum_n g(n)^p\le1$, which proves the claim.

Fix this $n_0$ and abbreviate
\[
 \Omega=\Omega_{n_0},\qquad v_j=v_j(n_0),\quad m_j=m_j(n_0),
 \qquad v=v_H .
\]
For \emph{every} $s\in\Omega$ we have the same $H$ comparisons
\begin{equation}\label{centred}
 B^{-1}m_j\le\sigma(I(s,v_j))\le Bm_j\qquad(1\le j\le H).
\end{equation}
This follows from \eqref{upper} and \eqref{lower} at the pair
$(s,n_0-s)$. At the smallest length, each grid interval of length $v$
meeting $\Omega$ has mass at most $B m_H$. There are at most $3B/m_H$
such intervals. Indeed the union of each one with its two neighbours
has mass at least $m_H/B$, and these unions overlap at most three times.

\subsection{Passing to the selected length}
The pairs counted in \eqref{common} need not all stop at length $v$.
The following estimate is the reason for retaining all the smaller
lengths as well.

\begin{lemma}\label{transfer}
For every grid interval $R$ of length $v$ and every fixed integer $t$,
\begin{equation}\label{transferineq}
 \sum_{\substack{s\in\Omega,\ s+t\in R\cap E_H\\
                  v(s+t)\le v,\ w_s(s+t)>0}}\sigma_s
 \le B\sigma(R).
\end{equation}
\end{lemma}

\begin{proof}
Let $\mathcal Q$ be the distinct stopping intervals $Q_H(s+t)$
arising on the left. Each is contained in $R$ because it meets $R$
and has length at most $v$. For a fixed $Q\in\mathcal Q$, choose
one contributing $s$ with $Q_H(s+t)=Q$. Then $Q-t$ contains $s$
and lies in $I(s,|Q|)$. Applying \eqref{upper} to this pair at its
own stopping length gives
\[
  \sigma(Q-t)\le\sigma(I(s,|Q|))\le B\sigma(Q).
\]
All sources with sum in $Q$ lie in $Q-t$, because $t$ is fixed.
The sum in \eqref{transferineq} is therefore at most
\[
 \sum_{Q\in\mathcal Q}\sigma(Q-t)
          \le B\sum_{Q\in\mathcal Q}\sigma(Q)\le B\sigma(R).
\]
The last step uses disjointness of the stopping intervals of all
lengths together.
\end{proof}

Why use a whole interval in \eqref{transferineq}? Take
$P=[0,2)$, mark only $P$, and let $H=1$, $\sigma_0=1$
and $f=\ind_{\{1\}}$. The pair $(0,1)$ satisfies
\eqref{cap}--\eqref{lower} and contributes one at $n=1$, even though
$\sigma(\{1\})=0$. Its stopping interval is $P$, and
$\sigma(P-1)=\sigma(P)=1$. Thus the comparison of interval masses
still holds even when the point carrying the sum has zero mass.

\section{One progression controls the whole chain}\label{finish}

We complete the proof of Lemma~\ref{depth}. First use the pairs
selected in \eqref{common} to find a progression at length $v$.
Then use \eqref{centred} to relate that same progression to every
length $v_j$. A different progression at each length would give no information
about how the masses change from one length to the next.

\subsection{The graph at length \texorpdfstring{$v$}{v}}
Denote the intervals of the translated grid of length $v$ by
$S_i=[\omega+iv,\omega+(i+1)v)$, $i\in\Z$. On a second copy of this grid write
$R_j=S_j$. Take $I=\{i:S_i\cap\Omega\ne\varnothing\}$. By
\eqref{centred},
\begin{equation}\label{source}
 |I|\le 3B/m_H,\qquad \sigma(S_i)\le Bm_H\quad(i\in I).
\end{equation}
For $i\in I$ and $j\in\Z$ give the pair $(i,j)$ weight
\[
 d_{ij}=\sum_{s\in S_i\cap\Omega}\sigma_s
       \sum_{\substack{n'\in R_j\cap E_H\\v(n')\le v}} w_s(n').
\]
The total weight is at least $\lambda$ by \eqref{common}. Our aim is
to apply Lemma~\ref{graph} with $N=1/m_H$. We have the required bound
for $|I|$. We next limit the number of second coordinates, the
weight of one pair, and the number of differences. Each restriction
will cost at most $\lambda/8$ in total weight.

To keep track of these restrictions, write
\[
 G_j=\sum_{n\in R_j}g(n)^p,\qquad
 r_k=\sum_{kv\le t<(k+1)v}f(t)^p\quad(k\in\Z).
\]
The first two rows below recall the bounds already obtained. The
last three give the conditions we shall impose, in order.

\begin{center}
\small
\renewcommand{\arraystretch}{1.2}
\begin{tabular}{@{}lll@{}}
\toprule
Parameter & Value or range & Role \\
\midrule
$B$ & $2\le B\le(2HK/\epsilon)^{C_p}$ & Mass comparisons in Lemma~\ref{keep} \\
$\lambda$ & $(\epsilon/2)^{2p}/(2B)$ & Lower bound for the total weight \\
$\eta$ & $\lambda/(48B^2)$ & Keep $\sigma(R_j)\ge\eta m_H$ \\
$D$ & $16B/\lambda$ & Keep $G_j\le Dm_H$ \\
$\gamma$ & $\lambda\eta/(24B^2)$ & Keep $r_{j-i-1}+r_{j-i}\ge\gamma m_H$ \\
\bottomrule
\end{tabular}
\end{center}

\smallskip
\noindent\emph{The number of second coordinates.}
Discard $R_j$ with $\sigma(R_j)<\eta m_H$. For fixed $t=n'-s$ each translated interval
$S_i+t$ meets at most two $R_j$, so at most $6B/m_H$ intervals can
occur. By Lemma~\ref{transfer}, the contributing sources for any
discarded $R_j$ have total mass at most $B\eta m_H$. Multiplying by
$f(t)^p$ and summing over $t$ gives a loss of at most
\[
 (6B/m_H)B\eta m_H\sum_t f(t)^p=6B^2\eta=\lambda/8 .
\]
There are at most $1/(\eta m_H)$ remaining intervals, since their
masses sum to at most one.

\smallskip
\noindent\emph{The weight of a pair.}
For fixed $t$ the interval
$R_j-t$ meets at most two $S_i$. By \eqref{source} their contributing
mass is at most $2Bm_H$. Multiplying by $f(t)^p$ and summing yields
$\sum_i d_{ij}\le2Bm_H$. Now discard those $j$ for which
$G_j>D m_H$. Since $\sum_j G_j\le1$, we lose at
most $2B/D=\lambda/8$. By \eqref{cap} every remaining pair satisfies
\begin{equation}\label{edge}
 d_{ij}\le B\sigma(S_i)G_j\le B^2D m_H^2.
\end{equation}

\smallskip
\noindent\emph{The number of differences.}
If $s\in S_i$ and $n'\in R_j$, then
\[
 (j-i-1)v\le n'-s<(j-i+1)v .
\]
For each $s$ the inner sum defining $d_{ij}$ is therefore at most
$r_{j-i-1}+r_{j-i}$. It follows that
\[
 d_{ij}\le Bm_H(r_{j-i-1}+r_{j-i}).
\]
Discard pairs for which $r_{j-i-1}+r_{j-i}<\gamma m_H$. At most $3B/(\eta m_H^2)$ pairs were
available after the first restriction. The loss is at most
$3B^2\gamma/\eta=\lambda/8$. Since $\sum_k(r_{k-1}+r_k)=2$, at
most $2/(\gamma m_H)$ differences remain.

\smallskip
Join a pair by an edge if it remains and has positive weight.
The total weight is at least $\lambda/2$, so \eqref{edge} gives at
least $\lambda/(2B^2D m_H^2)$ edges. Lemma~\ref{graph} now applies
with $N=1/m_H$ and
\[
 A=\max\{2,3B,\eta^{-1},2/\gamma,2B^2D/\lambda\}.
\]
The vertex counts refer to $I$ and to the remaining second coordinates.
Each entry in the maximum is bounded by a fixed power of $2B/\lambda$.
Recall that $B\le(2HK/\epsilon)^{C_p}$ and
$\lambda=(\epsilon/2)^{2p}/(2B)$. We obtain $I_0\subset I$ and a proper
progression $\Pi\supset I_0$ of rank $d$ such that
\begin{equation}\label{core}
 |I_0|\ge e^{-L}/m_H,\qquad |\Pi|\le e^L/m_H,\qquad d\le L,
 \qquad L=C_p(1+\log(HK/\epsilon))^{C_p}.
\end{equation}

\subsection{Comparing masses with counts}
For each $i\in I_0$ choose $s_i\in S_i\cap\Omega$. All these points
satisfy \eqref{centred} simultaneously at the same $H$ lengths.
We claim that, with $L'=C_p(1+\log(HK/\epsilon))^{C_p}$ for possibly
larger constants,
\begin{equation}\label{match}
 e^{-L'} b_\Pi(v_j/v)\le\frac{m_j}{m_H}\le
 e^{L'} b_\Pi(v_j/v)\qquad(1\le j\le H).
\end{equation}
The quotient $v_j/v$ is the radius at length $v_j$ measured in units
of the length used for the graph.

Fix $j$ and write $r=v_j$, $u=r/v$. To prove the upper bound on
$m_j/m_H$, take a maximal subcollection of the $s_i$ with mutual
distances strictly greater than $2r$. The intervals $I(s_i,r)$ for
the chosen points are disjoint, and each has mass at least $m_j/B$.
There are therefore at most $B/m_j$ chosen points. By maximality
every $s_i$ is within $2r$ of a chosen point. The indices of the
$v$-intervals in each such group have diameter at most $4u+2$.
They fit in $4u+3$ consecutive integers. Since $4u+3\le4(u+1)$,
four intervals of diameter at most $u$ suffice. Each contains at
most $b_\Pi(u)$ points of $\Pi$, by
the observation preceding \eqref{box}. Consequently
\[
 \frac{e^{-L}}{m_H}\le |I_0|
       \le \frac{4B}{m_j}b_\Pi(u).
\]
This gives the right-hand inequality of \eqref{match}.

For the other direction we bound the number of indices of $I_0$ in
$[k-u,k+u]$ for any $k\in\Z$. The corresponding $s_i$ lie in an
interval of length at most $(2u+1)v=2r+v$. We show that
\begin{equation}\label{localcount}
 \#\{i\in I_0:|i-k|\le u\}\le 15B^2\,m_j/m_H .
\end{equation}
For $r=v$ there are at most three indices and $m_j=m_H$. Otherwise
$r\ge2v$, so $2r+v\le5r/2$. Partition this interval into at most
five intervals of diameter at most $r/2$. In each part containing
a point $s_i$, fix one such point. For every $s_{i'}$ in this part,
\[
 I(s_{i'},v)\subseteq I(s_i,r),
\]
since $r/2+v\le r$. The smaller intervals overlap at most three
times. Indeed, the centres lie in distinct $v$-intervals and any
$2v+1$ consecutive integers meet at most three such intervals.
Each smaller interval has mass at least $m_H/B$, whereas
$\sigma(I(s_i,r))\le Bm_j$. Hence there are at most
$3B^2m_j/m_H$ points in the part, proving \eqref{localcount}.

By \eqref{box}, \eqref{core} and \eqref{localcount},
\[
 b_\Pi(u)\le 3^d\frac{|\Pi|}{|I_0|}\,15B^2\frac{m_j}{m_H}
       \le 15\cdot 3^d e^{2L}B^2\frac{m_j}{m_H}.
\]
Taking logarithms of the factors in the two bounds proves
\eqref{match}.

\subsection{Counting the lengths}
Apply Lemma~\ref{shape} to $\Pi$. The $H$ distinct dyadic numbers
$v_j/v$ lie in at most $2(d+1)$ ranges. On each range, for suitable
$c>0$, $\theta\in\{0,1\}$ and
$L''=L'+C(d+1)^2$, we have
\[
 e^{-L''}c(v_j/v)^\theta
      \le m_j/m_H\le e^{L''}c(v_j/v)^\theta.
\]
There are two reasons why such a range cannot contain many of the
selected lengths.

If $\theta=0$, the ratio of the largest to the smallest mass on the
range is at most $e^{2L''}$. Covering this interval of masses by
intervals of ratio two and using hypothesis~{\rm(ii)} of
Lemma~\ref{depth} bounds the number of indices by
$2(1+\lceil 2L''/\log 2\rceil)$.

If $\theta=1$, take the largest and smallest lengths $v_i\ge v_j$
in the range. The lower bound from the progression and the upper
bound \eqref{growth} for the ancestor $Q_i(n_0)$ of $Q_j(n_0)$ give
\[
 e^{-2L''}\frac{v_i}{v_j}\le \frac{m_i}{m_j}
              \le K\left(\frac{v_i}{v_j}\right)^{1/2}.
\]
Hence $\log(v_i/v_j)\le4L''+2\log K$. Since the lengths are dyadic
and distinct, this also bounds their number by a constant times
$1+L''+\log K$.

Summing over the ranges and using \eqref{core} yields
\[
 H\lesssim (d+1)(1+L''+\log K)
       \le C_p\big(1+\log(HK/\epsilon)\big)^{C_p}.
\]
To remove $H$ from the logarithm put $x=1+\log(K/\epsilon)\ge1$.
For constants $C,\beta$ depending only on $p$, the last estimate implies
$H\le Cx^\beta+C(\log H)^\beta$. Above a fixed threshold depending only on
$C,\beta$ the second term is at most $H/2$. Below that threshold the
desired bound follows from $x\ge1$. This proves \eqref{depthbound}
and completes the proof of Lemma~\ref{depth}. The deductions in
Sections~\ref{reduction} and~\ref{convolution} now prove
Theorem~\ref{main}.\hfill$\square$

\newpage
\section{How much of the norm does testing recover?}

Let
\[
 \mathfrak C_p=\sup_{\tau_p(a)<\infty}
        \frac{\norm{N_a}_{p\to p}^{\,p}}{\tau_p(a)}
\]
be the least admissible constant in \eqref{normbound}. The arithmetic
means give $\mathfrak C_p\ge(p/(p-1))^{p-1}$, a lower bound tending
to $e$ as $p\to\infty$. Higher order Ces\`aro means show that
$\mathfrak C_p$ tends to infinity.

\begin{proposition}\label{cesaro}
For every $1<p<\infty$,
\begin{equation}\label{bestlower}
 \mathfrak C_p\ \ge\
 \frac{\Gamma(1-1/p)^p}
 {\displaystyle\int_0^\infty(1-e^{-z})^p\,\frac{dz}{z^2}} .
\end{equation}
In particular
\[
 \mathfrak C_2\ge\frac{\pi}{2\log 2}>\frac{32}{15}>2,\qquad
 \liminf_{p\to\infty}\frac{\mathfrak C_p}{\log p}\ge e^{\gamma_{\rm E}} ,
\]
where $\gamma_{\rm E}$ is Euler's constant.
\end{proposition}

\begin{proof}
For a positive integer $m$ let $\mathcal C_m$ be the Ces\`aro matrix
of order $m$. Its weights and their partial sums are
\[
 a_n=\binom{n+m-1}{m-1},\qquad A_n=\binom{n+m}{m}.
\]
We write $\tau_p(\mathcal C_m)$ for the test of these weights.
The classical norm formula for Ces\`aro matrices
\cite[Eq.~(2.3)]{Roopaei} and the test formula proved below give
\begin{align}
 \norm{\mathcal C_m}_{p\to p}
   &=\frac{\Gamma(m+1)\Gamma(1-1/p)}{\Gamma(m+1-1/p)},\label{cesnorm}\\
 \tau_p(\mathcal C_m)
   &=1+\int_1^\infty\big[1-(1-1/t)^m\big]^p\,dt .\label{cestest}
\end{align}

To prove \eqref{cestest}, for $n\ge J$ write
\[
 (\mathcal C_m u_J)_n
   =1-\prod_{\nu=1}^m\left(1-\frac{J}{n+\nu}\right).
\]
The function $\phi(t)=[1-(1-1/t)^m]^p$ decreases on $[1,\infty)$
and is bounded by $(m/t)^p$. Comparing every factor with the first
and the last gives
\[
 \phi\left(\frac{n+m}{J}\right)
   \le(\mathcal C_m u_J)_n^p
   \le\phi\left(\frac{n+1}{J}\right).
\]
After summation over $n\ge J$ and division by $J$, the upper bound
is a right endpoint Riemann sum, at most $\int_1^\infty\phi(t)\,dt$.
The lower sum omits only the first $m-1$ terms of this sum. Their
total contribution is at most $(m-1)/J$. Both sums tend to the
integral for fixed $m$ as $J\to\infty$. The first $J$ rows contribute
one after normalization, proving \eqref{cestest}.

Already $p=m=2$ improves on arithmetic means. Indeed,
\[
 \tau_2(\mathcal C_2)=
 1+\int_1^\infty(4t^{-2}-4t^{-3}+t^{-4})\,dt=\frac{10}{3},
 \qquad \norm{\mathcal C_2}_{2\to2}=\frac83 ,
\]
so the ratio is $32/15$.

Next let $m\to\infty$ with $p$ fixed. The gamma quotient asymptotic
\cite[Eq.~(5.11.12)]{DLMF} applied to \eqref{cesnorm} gives
\[
 \frac{\norm{\mathcal C_m}_{p\to p}^{\,p}}{m}
       \longrightarrow \Gamma(1-1/p)^p .
\]
For the test, substituting $z=m/t$ in \eqref{cestest} gives
\[
 \frac{\tau_p(\mathcal C_m)}{m}
  =\frac1m+\int_0^m[1-(1-z/m)^m]^p\,\frac{dz}{z^2}
  \longrightarrow I_p:=\int_0^\infty (1-e^{-z})^p\,\frac{dz}{z^2}.
\]
Indeed $1-(1-z/m)^m\le\min(1,z)$ for $0\le z\le m$, and
$\min(1,z)^p/z^2$ is integrable. This proves \eqref{bestlower}.
For $p=2$, integration by parts and integration of a nonnegative
function in either order yield
\[
 I_2=2\int_0^\infty\frac{e^{-z}-e^{-2z}}{z}\,dz
    =2\int_1^2\int_0^\infty e^{-uz}\,dz\,du=2\log 2 .
\]
Use $\Gamma(1/2)=\sqrt\pi$ to obtain the stated lower bound.

It remains to estimate $I_p$ for large $p$. The transition in the
numerator takes place near $z=\log p$. Fix $0<\delta<1$. For $p$
large enough that $(1-\delta)\log p>1$, split the integral at $1$
and at $(1-\delta)\log p$. Using $1-e^{-z}\le z$ on the first part,
$(1-e^{-z})^p\le\exp(-p e^{-z})$ on the second and $1$ as an upper
bound for the numerator on the third gives
\[
 I_p\le\frac1{p-1}+\exp(-p^\delta)
             +\frac1{(1-\delta)\log p}.
\]
Integration over $z\ge(1+\delta)\log p$ alone gives
\[
 I_p\ge\frac{(1-p^{-(1+\delta)})^p}{(1+\delta)\log p}.
\]
Let $p\to\infty$ and then $\delta\downarrow0$. It follows that
$I_p\log p\to1$. Finally, the expansion of the logarithm of the
gamma function \cite[Eq.~(5.7.3)]{DLMF} gives
$p\log\Gamma(1-1/p)=\gamma_{\rm E}+O(1/p)$.
This proves the assertion about the limit inferior.
\end{proof}

The proof gives the asymptotic size of the lower bound in
\eqref{bestlower}. It remains to determine the growth of
$\mathfrak C_p$ and, even at $p=2$, whether the Ces\`aro matrices
of increasing order give the optimal value.

\section*{Use of generative AI}
OpenAI's ChatGPT was used in developing and checking the mathematical
arguments, including the convolution and stopping interval estimates,
in locating references, and in preparing the manuscript. A review
generated by Anthropic's Claude was used to check the proof and
guide revisions to the exposition and references.

\end{document}